\documentclass[12pt]{article}

\usepackage{iftex}
\ifpdftex
\usepackage{CJKutf8}
\AtBeginDocument{\begin{CJK*}{UTF8}{gbsn}}
\AtEndDocument{\end{CJK*}}
\else
\usepackage[scheme=plain]{ctex}

\newenvironment{CJK*}[2]{}{}
\fi

\usepackage{amsmath,amsthm,amssymb,amsfonts,mathtools}
\usepackage{booktabs}
\usepackage{color,colordvi}
\usepackage{soul}
\usepackage{fullpage}

\usepackage[letterpaper,top=2cm,bottom=2cm,left=3cm,right=3cm,marginparwidth=2cm]{geometry}

\usepackage[colorlinks=true, allcolors=blue]{hyperref}
\usepackage[capitalise]{cleveref}
\usepackage{standalone}
\usepackage{indentfirst}
\usepackage[affil-it]{authblk}
\usepackage{diagbox}
\usepackage{changes}
\usepackage{enumitem}
\usepackage{bbm}
\usepackage{orcidlink}

\newtheorem{theorem}{Theorem}[section]
\newtheorem{lemma}[theorem]{Lemma}

\newtheorem*{claim*}{Claim}

\newcommand{\EE}{\mathbb{E}}

\DeclareMathOperator{\Aut}{\mathrm{Aut}}

\DeclareMathOperator{\End}{\mathrm{End}}
\DeclareMathOperator{\Pois}{\mathrm{Poisson}}

\DeclarePairedDelimiter{\set}{\lbrace}{\rbrace}

\DeclarePairedDelimiter{\lrparen}{\lparen}{\rparen}
\DeclarePairedDelimiter{\lrbracket}{\lbrack}{\rbrack}
\DeclarePairedDelimiter{\lrbrace}{\lbrace}{\rbrace}

\title{The probability limits of a random graph or digraph being asymmetric, unretractive, or rigid}

\author{Da Zhao\footnote{email: zhaoda@ecust.edu.cn}~\orcidlink{0000-0002-9582-0778}}
\affil{School of Mathematics, East China University of Science and Technology, Shanghai, China.}

\author{Tianxiao Zhao\footnote{email: zhaotianxiao@hit.edu.cn}~\orcidlink{0009-0008-0432-8894}}
\affil{School of Mathematics, Harbin Institute of Technology, Harbin, China}

\date{}

\begin{document}

\maketitle

\begin{abstract}
    We find the limiting probability that a random graph in $G(n, p)$ or a random (loopless) digraph $D(n, p)$ being asymmetric, unretractive, or rigid for $p = p_n$ in whole range $0 < p < 1$. 
    It turns out the phenomenon of asymmetry and rigidity varying on edge/arc probability $p$ coincides for random graphs and random digraphs. 
    However, the phenomenon of unretractiveness is different for random dense graphs and random dense digraphs. 
\end{abstract}


\section{Introduction}

A graph is a pair $(V, E)$, where $V$ is the set of vertices and $E \subseteq \binom{V}{2}$ is the set of edges. 
A (loopless) digraph is a pair $(V, A)$, where $V$ is the set of vertices and $A \subseteq V \times V \setminus \set{(v,v) : v \in V}$ is the set of arcs. 
All graphs and digraphs in this paper are finite. 
A homomorphism from a graph $G_1 = (V_1, E_1)$ to a graph $G_2 = (V_2, E_2)$ is a map $f_V : V_1 \to V_2$ which preserves edges. 
An endomorphism of a graph is a homomorphism of a graph to itself. 
An automorphism of a graph is a bijective endomorphism. 
The set of all automorphisms and the set of all endomorphisms of a graph $G$ is denoted by $\Aut(G)$ and $\End(G)$ respectively. 
Similarly, we have homomorphism, endomorphism, automorphism for digraphs. 
A graph or a digraph is called \emph{asymmetric} if its automorphism group is trivial. 
A graph or a digraph is called \emph{retractive} if there exists a non-injective endomorphism, namely $\End \setminus \Aut \neq \emptyset$. 
Otherwise it is called \emph{unretractive}. 
A retraction is an endomorphism fixing its image pointwise. 
If non-injective endomorphism exists, there is a proper retraction fixing the image by taking idempotent power. 
Being unretractive is equivalent to non-existence of proper retractions. 
A graph or a digraph is called \emph{rigid} if it is asymmetric and unretractive. 

Improving P\'olya's work, Wright~\cite{Wright} gives a threshold of a graph being asymmetric. 
Linial and Mosheiff~\cite{LM} discuss the sparser random graph and use the word rigidity for asymmetry in our sense. 
We distinguish the two notions as in K\"otters~\cite{Kotters} where an alternative of rigidity with high probability is provided for $G(n, 1/2)$. 
The original rigidity result was announced by Erd\H{o}s in the mid sixties, though never published. 
Babai~\cite{graham1995HandbookCombinatorics} writes that such a proof can be obtained by modifying the proof in~\cite{erdos1963AsymmetricGraphs}.
Babai also states that the proportion of non-rigid random graph in $G(n, 1/2)$ is $O(n^2 \lrparen*{\frac{3}{4}}^n)$. 

Bonato and Pra{\l}at~\cite{BP} studied random cores, namely unretractive graphs, including how deleting an edge changes the available homomorphisms. 
Wang's preprint~\cite{Wang} gives the sharp sparse unretractiveness threshold for $p\leq 1/2$. 
In this paper we greatly simplify Wang's proof and investigate the whole range $0 < p < 1$ for all phase transition thresholds of asymmetry, unretractiveness, and rigidity.
We find that the phenomenon of asymmetry and rigidity varying on edge/arc probability $p$ coincides for random graphs and random digraphs. 
However the phenomenon of unretractiveness is \textbf{different} for random dense graphs and random dense digraphs.  

Throughout the paper, we take the following setting.
Let $p = p_n$ be a sequence in $(0,1)$ and $q = 1-p_n$. 
Put 
\begin{align}
    z = n \min(p, q), \quad L = \ln n, \quad K = L + \ln L, \quad N = \binom{n}{2}.
\end{align}
Define the following functions for shorthand. 
\begin{align}
    F(x) = \exp(-e^{-x}), \quad A(x) = (1 + e^{-x}) F(x), \quad \mu(t) = t^2 \lrparen{e^{-2t} - \frac{1}{2} e^{-4t}}
\end{align}
Let $G \sim G(n, p_n)$ and $D \sim D(n, p_n)$ be random graphs and random loopless digraphs respectively. 

\begin{theorem}\label{thm:main}
    \begin{enumerate}[label=(\roman*)]
        \item The probability that a random graph or digraph being asymmetric is governed by function $A$. 
        The behaviors for graphs and digraphs are \textbf{similar}.
        \begin{equation}
            \Pr(G \text{ is asymmetric}) = A(z - L) + o(1) 
        \end{equation}
        and
        \begin{equation}
            \Pr(D \text{ is asymmetric}) = A(2z - L) + o(1). 
        \end{equation}
        \item The probability that a random graph or digraph being unretractive is governed by function $F$ and $\mu$. 
        The behaviors for dense graphs and dense digraphs are \textbf{different}.  
        \begin{equation}
            \Pr(G \text{ is unretractive}) = F(z - K) + p^N + o(1) 
        \end{equation}
        and
        \begin{equation}
            \Pr(D \text{ is unretractive}) = F(2np - K)\exp(-\mu(nq)) + o(1). 
        \end{equation}
        \item The probability that a random graph or digraph being rigid is governed by function $F$ and $A$. 
        The behaviors for graphs and digraphs are \textbf{similar}.
        \begin{equation}
            \Pr(G \text{ is rigid}) = F(z - K) + o(1) 
        \end{equation}
        and
        \begin{equation}
            \Pr(D \text{ is rigid}) = F(2np - K)A(2nq - L) + o(1). 
        \end{equation}
    \end{enumerate}
\end{theorem}

\begin{theorem}
    \begin{enumerate}[label=(\roman*)]
        \item The limiting probability that a random graph or digraph is asymmetric is summarized in~\cref{tbl:threshold-asymmetric}. 
        \item The limiting probability that a random graph or digraph is unretractive is summarized in~\cref{tbl:threshold-unretractive}. 
        The smallest limiting probability for dense digraph is approximately $0.88093$, attained at $nq \to 1.06711$. 
        \item The limiting probability that a random graph or digraph is rigid is summarized in~\cref{tbl:threshold-rigid}. 
    \end{enumerate}
\end{theorem}

\begin{table}[htbp]
    \centering
    \begin{tabular}{llc}
        \toprule[2pt]
        Model & Condition & Limiting probability\\
        \midrule[2pt]
        $G(n, p)$ & $z - L \to -\infty$ & $0$ \\
        & $z - L \to c$ & $A(c)$ \\
        & $z - L \to +\infty$ & $1$ \\
        \midrule
        $D(n, p)$ & $2z - L \to -\infty$ & $0$ \\
        & $2z - L \to c$ & $A(c)$ \\
        & $2z - L \to +\infty$ & $1$ \\
        \bottomrule[2pt]
    \end{tabular}
    \caption{limiting probability that a random graph or digraph is asymmetric}\label{tbl:threshold-asymmetric}
\end{table}

\begin{table}[htbp]
    \centering
    \begin{tabular}{llc}
        \toprule[2pt]
        Model & Condition & Limiting probability\\
        \midrule[2pt]
        $G(n, p)$, $p \leq 1/2$ & $np - K \to -\infty$ & $0$ \\
        & $np - K \to c$ & $F(c)$ \\
        & $np - K \to +\infty$ & $1$ \\
        \midrule
        $G(n, p)$, $p \geq 1/2$ & $nq - K \to +\infty$ & $1$ \\
        & $nq - K \to c$ & $F(c)$ \\
        & $nq - K \to -\infty$, $n^2 q \to +\infty$ & $0$ \\
        & $n^2 q \to a \geq 0$ & $e^{-a/2}$ \\
        \midrule[2pt]
        $D(n, p)$, $p \leq 1/2$ & $2np - K \to -\infty$ & $0$ \\
        & $2np - K \to c$ & $F(c)$ \\
        & $2np - K \to +\infty$ & $1$ \\
        \midrule
        $D(n, p)$, $p \geq 1/2$ & $nq\to +\infty$ & $1$ \\
        & $nq \to c > 0$ & $\exp\lrbracket{-\mu(c)}$ \\
        & $nq\to 0$ & $1$ \\
        \bottomrule[2pt]
    \end{tabular}
    \caption{limiting probability that a random graph or digraph is unretractive}\label{tbl:threshold-unretractive}
\end{table}

\begin{table}[htbp]
    \centering
    \begin{tabular}{llc}
        \toprule[2pt]
        Model & Condition & Limiting probability\\
        \midrule[2pt]
        $G(n, p)$ & $z - K \to -\infty$ & $0$ \\
        & $z - K \to c$ & $F(c)$ \\
        & $z - K \to +\infty$ & $1$ \\
        \midrule[2pt]
        $D(n, p)$, $p \leq 1/2$ & $2np - K \to -\infty$ & $0$ \\
        & $2np - K \to c$ & $F(c)$ \\
        & $2np - K \to +\infty$ & $1$ \\
        \midrule
        $D(n, p)$, $p \geq 1/2$ & $2nq - L \to +\infty$ & $1$ \\
        & $2nq - L \to c$ & $A(c)$ \\
        & $2nq - L \to -\infty$ & $0$ \\
        \bottomrule[2pt]
    \end{tabular}
    \caption{limiting probability that a random graph or digraph is rigid}\label{tbl:threshold-rigid}
\end{table}

\section{Asymmetry}

\begin{lemma}\label{lem:degrees}
    Let $H\sim G(n,r)$, $d=nr$, and let $I$ and $J$ be its numbers of vertices of degree zero and one, respectively. 
    \begin{enumerate}[label=(\roman*)]
        \item If $d-L\to c\in\mathbb R$, then $I$ converges in distribution to $\Pois(e^{-c})$. 
        \item If $d-L\to-\infty$, then $I\to\infty$ in probability.
        \item If $d-L\to+\infty$, then $I=0$ with high probability. 
    \end{enumerate}
    Moreover,
    \begin{enumerate}[resume,label=(\roman*)]
        \item if $d-K\to c\in\mathbb R$, then $J$ converges in distribution to
$\Pois(e^{-c})$.
        \item if $d-K\to+\infty$, then $J=0$ with high probability.
        \item if $d-K\to-\infty$ and $n^2r\to\infty$, then $J\to\infty$ in probability.
        \item if $n^2r\to a\in[0,\infty)$, then $H$ is a matching plus isolates
        with high probability, and $\Pr(J=0)\to e^{-a/2}$.
    \end{enumerate}
\end{lemma}

\begin{proof}
    First we consider the isolated vertices, namely vertices of degree zero. 
    Write $(u)_k=u(u-1)\cdots(u-k+1)$. 
    For fixed nonnegative integer $k$, consider prescribed ordered $k$-tuples of isolates and then use linearity of expectation, we have
    \begin{equation}
        \EE[(I)_k]=(n)_k(1-r)^{\binom{n}{2} - \binom{n-k}{2}}.
    \end{equation}
    At $d=L+c+o(1)$ this tends to $e^{-kc}$, proving the Poisson limit by factorial moments. 
    Above the window $\EE I\leq n e^{-d+r}=o(1)$. 
    Below it $\EE I\sim n e^{-d}\to\infty$ and $\EE[(I)_2]/(\EE I)^2\to 1$.
    
    Next we consider the pendent vertices, namely vertices of degree one. 
    Put $\ell=(n-1)r(1-r)^{n-2}$. Then $\EE J=n\ell$.
    Above $K$ by a diverging amount, $n\ell\leq nd e^{-d+2r}=o(1)$.
    If $d-K\to-\infty$ and $n^2 r \to +\infty$, then $n\ell\sim nd e^{-d}\to\infty$. 
    Indeed, for $d\leq 1$ use $nd\to\infty$, for $1<d\leq L/2$ use $ne^{-d}\ge\sqrt n$, and for $d>L/2$ use $nd e^{-d}=(d/L)e^{K-d}$. 
    For two distinct vertices the probability that both are pendents, divided by $\ell^2$, is
    \begin{align}
        \frac{1}{(n-1)^2r}+\frac{(n-2)^2}{(n-1)^2(1-r)}=1+o(1)  
    \end{align}
    if $d-K\to-\infty$ and $n^2 r \to +\infty$. 
    The two terms correspond to adjacency and nonadjacency of the two pendents.
    Chebyshev's inequality proves (vi).
    
    Suppose $d=K+c+o(1)$. 
    Then the probability that $k$ prescribed vertices are pendents with no edges in between is equal to
    \begin{align}
        (1-r)^{\binom k2}\big[(n-k)r(1-r)^{n-k-1}\big]^k\sim\ell^k.
    \end{align}
    Their internal edges, if present, form a matching. Each prescribed internal
    matching of size $j\ge1$ changes the displayed probability by a factor $[(1-r)/((n-k)^2 r)]^j=o(1)$. 
    Thus $\EE[(J)_k]\to e^{-kc}$.
    Finally, if $n^2r\to a\in[0,\infty)$, then the expected number of incident edge pairs is $n\binom{n-1}2 r^2=o(1)$ and $\Pr(H\text{ edgeless})=(1-r)^N\to e^{-a/2}$.
\end{proof}

\begin{lemma}[Chernoff tail bound]\label{lem:binomial-half-bound}
    Let $X$ follow the binomial distribution. 
    Then 
    $$\Pr(X\leq \EE X/2)\leq \exp(-\EE X/8).$$
\end{lemma}

\begin{lemma}\label{lem:aut}
    Suppose $H\sim G(n,r)$ with $r\leq 3/4$ and $d=nr\geq L-O(1)$.
    With high probability every automorphism fixes every nonisolated vertex.
\end{lemma}

\begin{proof}
    Any automorphism moving a nonisolated vertex can be modified to fix all isolated vertices. 
    Fix a permutation $\sigma$ with $T$ the support, namely the set of moving vertices, of size $k \geq 2$.
    There are at most $n^k$ such permutations. 
    We say an unordered pair meeting $T$ if at least one of the element is in $T$.
    There are $M = \binom{n}{2} -  \binom{n-k}{2} = k(n-(k+1)/2)$ unordered pairs meeting $T$. 
    Among them at most $k/2$ are fixed pairs by $\sigma$, one per transposition. 
    Consider the event $E_\sigma \coloneqq \{\sigma\in\Aut(H)\}$.
    We divide into two cases $d \geq 32L$ and $L-O(1)\leq d\leq 32L$.
    
    If $d\geq 32L$, each orbit of length $j\ge2$ is constant, namely edges in an orbit are all present or non present, with probability
    \begin{equation}
        (1-r)^j+r^j\leq ((1-r)^2+r^2)^{j/2}\leq e^{-r(1-r)j}.
    \end{equation}
    Since edges in different orbits are independent, we have $\Pr(E_\sigma)\leq e^{-r(1-r)(M-k/2)}\leq n^{-3k}$ for large $n$.
    Summation over $k$ proves the claim in this range.
    
    If $L-O(1) \leq d \leq 32 L$. 
    Let $X_T$ be the number of present pairs meeting $T$, and set $w = n^{1/3}$. 
    Let $X_{O}$ be the number of present pairs in an orbit $O$ and $E_O$ be the event that the edge indicator is constant in the orbit $O$. 
    Note that 
    \begin{align}
        \EE[\mathbf 1_{E_O} w^{X_O}] = (1-r)^{j} + r^j w^j = (1-r)^j \lrbracket*{1 + \lrparen{\frac{rw}{1-r}}^j}.
    \end{align}
    Since edges in different orbits are independent, we have 
    \begin{align*}
        \EE[\mathbf 1_{E_\sigma} w^{X_T}]
        &= (1-r)^M\prod_{O}\big[1+(rw/(1-r))^{|O|}\big]\\
        &\leq \exp\big[-rM+O(krw+M r^2w^2)\big]
        =\exp[-rM+o(k)] .
    \end{align*}
    
    If $k\leq n/5$ and $T$ contains no isolates, then $X_T\geq k/2$. Markov's inequality bounds the probability for any such permutation of support size $k$ by
    \begin{align}
        n^k w^{-k/2}\exp[-rM+o(k)] \leq n^{-(1/15-o(1))k}.
    \end{align}
    Indeed, $M\geq k(9n/10-1/2)$. These bounds sum to $o(1)$.
    
    If $k>n/5$, then $rM = \Omega(n\log n)$. 
    A union bound over at most $2^n$ choices of $T$ gives $X_T\geq rM/2$ simultaneously with high probability.
    On this event the same Markov bound with $w^{-rM/2}$ in place of $w^{-k/2}$
    is $\exp[-\Omega(k\log^2 n)]$ after counting permutations. This finishes
    the proof.
\end{proof}

\begin{proof}[Proof of~\cref{thm:main} (i)]
    Note that the complement graph preserve the automorphism group. 
    So we may consider $G(n, t)$ with $t = \min(p, 1-p)$. 
    Note that the complement digraph preserve the automorphism group. 
    So we may consider $H \sim G(n, 2t - t^2)$ with $t = \min(p, 1-p)$ by forgetting the orientations of arcs. 
    Every directed automorphism preserves $H$, and every permutation of the isolates of $H$ is a directed automorphism. 
    Thus \cref{lem:degrees,lem:aut} give the probability of existing at most one isolate.
    Explicitly, for $b=1$ in the graph model and $b=2$ in the digraph model, if $bnt-L\to c\in\mathbb R$, then
    \begin{align*}
        &\Pr(\text{graph or digraph is asymmetric})\\
        &=\Pr(I\leq 1)+o(1)\longrightarrow
        \Pr\big(\Pois(e^{-c})\leq 1\big)=(1+e^{-c})e^{-e^{-c}} = A(c). \qedhere
    \end{align*}
\end{proof}

\section{Unretractiveness and rigidity}

\subsection{When the graph is sparse}

Call a vertex low if its degree is at most $30$, and high otherwise.

\begin{lemma}\label{lem:local}
    Let $H\sim G(n,r)$ and $K-O(1)\leq d=nr\leq L^4$. 
    With high probability all of the followings hold.
    \begin{enumerate}[label=(\roman*)]
        \item $H$ has no $K_4$, and any two vertices have at most two common neighbors.
        \item Distinct low vertices are at distance at least three. No low vertex
        lies on a triangle or on a cycle of length four.
        \item Every induced subgraph on nonempty vertex subset $U$ with $|U|\leq n/d^4$ has fewer than $2|U|$ edges.
    \end{enumerate}
\end{lemma}

\begin{proof}
    The expected numbers of copies of $K_4$ and $K_{2,3}$ are respectively $O(n^4r^6)$ and $O(n^5r^6)$, both are of $o(1)$. 
    This concludes (i) by Markov inequality.
    
    Conditional on the edges of a fixed path or cycle on at most four vertices, the probability that a specified vertex being low
    is at most
    \begin{align}
        \Pr\big(\operatorname{Bin}(n-4,r)\leq 30\big)
        \leq C(1+d)^{30}e^{-d}\leq n^{-1+o(1)}.    
    \end{align}
    The edges from two specified vertices to the outside are independent.
    Consider the union bound over paths of lengths one and two with low endpoints, and cycles of lengths three and four containing a low vertex. 
    Such probability is at most
    \begin{align}
        O \big(n(d+d^2)n^{-2+o(1)}+(d^3+d^4)n^{-1+o(1)}\big)=o(1).
    \end{align}
    This concludes (ii).
    
    For (iii), the union bound for $u=|U|$ is $\binom nu\binom{\binom u2}{2u}r^{2u} \leq [(en/u)(eur/4)^2]^u$. 
    Its base is $O(d^2u/n)=O(d^{-2})$,
    so summing over $u$ gives $o(1)$.
\end{proof}

\begin{lemma}\label{lem:sparse}
    For $H\sim G(n,r)$ with $d=nr\leq L^4$, the events $\lrbrace{H \text{ is unretractive}}$ and $\lrbrace{\delta(H) \geq 2}$ agree with high probability, namely
    \begin{align}
        \Pr\lrparen*{\mathbf{1}\lrbrace{H \text{ is unretractive}} = \mathbf{1}\lrbrace{\delta(H) \geq 2}} \to 1.
    \end{align}
\end{lemma}

\begin{proof}
    For $n\ge3$ an isolated vertex can be mapped to another vertex. 
    If a pendent's neighbor has a second neighbor, send the pendent there. 
    If the pendent belongs to an isolated edge, map that edge to another edge if another edge exists.
    If there is no other edge, move an isolated vertex to an endpoint of the edge while fixing the other vertices. 
    This justifies the necessity of $\delta(H) \geq 2$. 
    If $d \leq K - O(1)$ by a diverging amount it fails with high probability by Lemma~\ref{lem:degrees}. 
    We may assume $d\geq K-O(1)$.
    
    Fix the image $S$ of a proper retraction $f$, and put $T=[n]\setminus S$, $s=|S|$, and $k=|T|>0$. 
    For each $x\in T$, every neighbor in $S$ is a common neighbor of $x$ and $f(x)$. 
    By~\cref{lem:local}(i),
    \begin{equation}\label{cut}
        |N_H(x)\cap S|\leq 2, \qquad e_H(S,T) \leq 2k,
    \end{equation}
    where $N_H(x)$ is the set of neighbors of $x$ in $H$ and $e_H(S, T)$ is the number of edges with one endpoint in $S$ and another in $T$. 
    
    Assume $\delta(H)\ge2$. 
    A low vertex $x\in T$ needs a neighbor in $T$, since two neighbors in $S$ would give a four-cycle through $x$ and $f(x)$. That
    neighbor must be high. Hence $T$ contains high vertices. 
    By~\cref{lem:local}(ii), each high vertex of $T$ has at least $31-2-1=28$ high neighbors in $T$.
    Those high vertices alone contradict (iii) if $k\leq n/d^4$.
    
    Suppose $k>n/d^4$. 
    The number of crossing edges $e_H(S, T)$ for a fixed choice of $T$ has mean $rsk$. 
    
    We first rule out \eqref{cut} for $s\ge32n/d$.
    
    If $k\leq n/2$, the mean is at least $dk/2$. 
    The union bound over these $k$ is at most $\sum_{n/d^4 < k < n/2}(ed^4e^{-d/16})^k=o(1)$.
    
    If $k>n/2$ and $s\ge32n/d$, the mean is at least $32k$.
    The union bound over all $2^n$ sets $T$ is at most $2^n e^{-2n}=o(1)$.
    
    Both estimates use~\cref{lem:binomial-half-bound}. 
    
    For the remaining possibility $s<32n/d$, we use $\chi(H)\leq \chi(H[S])$, since a coloring of the image
    pulls back along the retraction.
    Put $h=\lceil\log d\rceil$. 
    With high probability every induced subgraph on nonempty $U$ of size $u\leq 32n/d$ has fewer than $hu$ edges. 
    Indeed, the union bound for a fixed size $u$ is at most
    \begin{align}
        \left[\frac{en}{u}\left(\frac{eur}{2h}\right)^h\right]^u.
    \end{align}
    The base increases in $u$ and is at most $(ed/32)(16e/h)^h=o(1)$.
    Thus every nonempty induced subgraph of $H[S]$ has a vertex of degree
    at most $2h-1$. Successive deletion and greedy coloring in reverse order
    give $\chi(H[S])\leq 2h$. On the other hand, with $a=\lceil 4n\log d/d\rceil$,
    \begin{align}
        \Pr(\alpha(H)\geq a)\leq \left[\frac{en}{a}e^{-r(a-1)/2}\right]^a=o(1),
    \end{align}
    where $\alpha(H)$ is the independence number of $H$. 
    Consequently $\chi(H)\geq n/\alpha(H)>n/a>2h$ for large $n$ on this
    event's complement. The contradiction proves~\cref{lem:sparse}.
\end{proof}

\subsection{When both the graph and its complement are dense}

\begin{lemma}\label{lem:central}
    If $n\min(p,q)\geq L^4$, then $G(n,p)$ is unretractive with high probability.
\end{lemma}

\begin{proof}
    Use the same $S,T,s,k$ for a proposed retraction. 
    There are at most $n^{2k}$ maps moving $k$ vertices. 
    Set $B=\lceil4L\rceil$. 
    
    If $p\leq 1/2$, then the clique number is at most $B$ with high probability, by $n^B2^{-\binom B2}=o(1)$. 
    The maximum degree is at most $2n/3$ with high probability by a binomial upper tail bound. 
    For each map, condition only on $G[S]$ and require these bounds on $G[S]$. 
    They hold on $G[S]$ whenever they hold on $G$.
    
    If $k\leq n/6$, each moved vertex has at least $s-2n/3\geq n/6$ forbidden neighbors in $S$. 
    The conditional probability is at most $e^{-pnk/6}$.
    If $k>n/6$, then form a graph on $T$ joining $x,y$ if $f(x)f(y)$ is an edge of $G[S]$. 
    Its clique number is at most $B$, as a clique maps injectively to a clique. 
    By Tur\'an's theorem at least $k^2/(2B)-k/2\geq k^2/(3B)$
    pairs in $T$ are forbidden. The probability is at most $e^{-pk^2/(3B)}$.
    Both bounds sum to $o(1)$ since $np\geq L^4$.
    
    If $p\ge1/2$, the same clique bound for the complement implies all fibers $f^{-1}(x)$ with $x \in S$ have size at most $B$ with high probability. Count only maps with that property. 
    Let $Y=f(T)$, $m=|Y|$. 
    Then $s\geq n/B$ and $m\geq k/B$. 
    For each unordered pair in $S$ meeting $Y$, choose an endpoint $y\in Y$, call the other $v$, and select $x\in T$ with $f(x)=y$. It is forbidden that $yv$ is missing while $xv$ is present. 
    The pairs tested for distinct $\{y,v\}$ are disjoint as edge
    variables, since $xv$ determines its image pair. 
    The probability is at most
    \begin{align}
        (1-pq)^{m(s-(m+1)/2)} \leq \exp[-qkn/(6B^2)].
    \end{align}
    Here $s-(m+1)/2\geq s/3$ for large $n$. 
    As $nq\geq L^4$, the sum over $k$ is $o(1)$.
\end{proof}

\subsection{When the graph is dense}

Consider the complement graph $H=\overline G\sim G(n,q)$, which records all missing edges. 
A pendent $y$ of $H$ has a unique neighbor $x$ there in $H$. 
In $G$, the vertex $y$ is adjacent to every vertex other than $x,y$. Thus sending $x$ to $y$ and fixing all other vertices gives a proper retraction of $G$.

\begin{lemma}\label{lem:dense}
    If $d=nq\leq L^4$, then with high probability $G$ is unretractive if and only if $H$ has no vertices of degree one.
\end{lemma}

\begin{proof}
    When $d-K\to-\infty$ and $n^2q\to+\infty$, Lemma~\ref{lem:degrees} gives
    a pendent with high probability. 
    When $n^2q$ is bounded, $H$ is a matching plus isolates
    with high probability. 
    On that event $H$ has no pendents only when $G$ is complete.
    It remains to treat $K-O(1) \leq d \leq L^4$.
    
    Apply~\cref{lem:local} on $H$ and suppose that $H$ has no pendents.
    For a proper retraction $f$ of $G$, put
    \begin{align}
        S=f([n]),\quad T=[n]\setminus S,\quad Y=f(T),\qquad
        s=|S|,\quad k=|T|,\quad m=|Y|.
    \end{align}
    Fibers are cliques in $H$. 
    Since $H$ has no $K_4$, each fiber is of size at most $3$. 
    Since $y \in Y \subseteq S$ belongs to a fiber, each $y \in Y$ has at most two preimages in $T$.  
    Hence $s\geq n/3$ and $m\leq k\leq 2m$.
    For each $y\in Y$ choose $x\in T$ with $f(x)=y$. 
    We have $xy\in E(H)$ and
    \begin{equation}\label{reverse}
        N_H(y)\cap S\subseteq N_H(x)\cap S.
    \end{equation}
    Indeed, an edge $xv$ of $G$ with $v\in S$ would force $yv$ to be an
    edge of $G$. 
    Thus $y$ has at most two neighbors in $S$ by the codegree
    bound. 
    If $y$ is low in $H$, it has no neighbors in $S$ in $H$, since such a neighbor would form a triangle in $H$ through $y$.
    We divide into two cases depending on whether $Y$ is small or large. 
    
    If $Y$ is small, say $m\leq n/(3d^4)$. 
    Let $a$ and $b$ be the counts of low and high vertices of $Y$, respectively.
    A low target has exactly one moved preimage, since two would form a
    triangle with it. 
    It has at least two neighbors in $H$, since $xy$ is
    present and pendents are excluded. 
    All these neighbors are in $T$, and distinct low targets have disjoint neighborhoods. 
    Therefore
    \begin{align}
        2a\leq k\leq a+2b,\qquad b\geq m/3.
    \end{align}
    Each high target has at least $31-2=29$ neighbors in $T$.
    Thus the induced subgraph on $Y \cup T$ contains at least $29b\ge29m/3>2|Y\cup T|$ edges, contradicting
    Lemma~\ref{lem:local}(iii).
    
    Suppose $Y$ is large. 
    For fixed disjoint $Y,T$ with $m>n/(3d^4)$ and the above size constraints, the number of $H[S]$ edges meeting $Y$
    is binomial with mean
    \begin{align}
        q m\big(s-(m+1)/2\big)\geq dm/7
    \end{align}
    for large $n$. 
    Indeed, $m \leq s$ and $s \geq n/3$ implies $s - (m+1)/2 \geq (s-1)/2 \geq n/6 - O(1) \geq n/7$ for large $n$. 
    By \eqref{reverse} there are at most $2m$ such edges, an
    event of probability at most $e^{-dm/56}$. 
    For each $m$, the number of choices is at most $(2m+1)(en/m)^{3m}$, using $m\leq k\leq 2m$.
    Since $en/m\leq 3ed^4$, the sum over $m$ is $o(1)$.
\end{proof}

\subsection{Summary for graphs}
Note that~\cref{lem:sparse,lem:central,lem:dense} imply that, with high probability the two events
\begin{align}
    \lrbrace{G\text{ is unretractive}}\quad \text{ and }\quad \lrbrace{
    \delta(G)\ge2\ \text{and}\ \overline G\text{ has no pendents}}
\end{align}
agree.
Indeed, in the central range both minimum degrees are at least two
with high probability, and close to either endpoint the denser graph has that property.
Lemma~\ref{lem:degrees} gives $\Pr(G\text{ is unretractive})=F(z-K)+p^N+o(1)$.
In the regime $n^2q=O(1)$ the unretractive event agrees with high probability with being complete graph, which prevents rigidity. 
When $z\geq K-O(1)$ asymmetry
holds with high probability, since $K-L\to\infty$. In the remaining regimes with
$z-K\to-\infty$ and $n^2q\to\infty$ the unretractive probability tends to zero.
Thus $\Pr(G \text{ is rigid})=F(z-K)+o(1)$, completing the graph model in~\cref{thm:main}.

\subsection{Digraph}

We consider two undirected graph associated with the digraph $D=D(n,p)$. 
The
underlying graph $H_1$ joins $x,y$ when at least one arc between them
is present. 
The graph $H_2$ joins them when both are present. 
Then
\begin{align}
    H_1\sim G(n,2p-p^2),\qquad H_2\sim G(n,p^2),\qquad
    \End(D)\subseteq\End(H_1)\cap\End(H_2).
\end{align}
Thus unretractiveness in either undirected model forces $D$ to be unretractive, because every endomorphism of $D$ is then injective.

\subsection{When the digraph is sparse}

We first consider sparse digraphs.
Suppose $p\leq 1/2$. 

Put $r=2p-p^2$. 
Then $r\leq 3/4$ and $nr=2np+o(1)$
whenever $np=O(L)$. 
If $2np-K\to+\infty$, then $nr-K\to+\infty$.
The graph result for $H_1$ gives unretractiveness of $D$ with high probability.

To prove the converse and the limit inside the window, assume $2np\leq K+O(1)$. 
For $2np\leq 0.9L$, $H_1$ has isolates with high probability, and these can be mapped to other vertices in $D$. 
Otherwise, consider an underlying pendent $x$ with neighbor $y$. If its only arc is $x\to y$ and there is another arc $v\to y$ with $v\ne x$, sending $x$ to $v$ is a retraction. 
The case $y\to x$ uses another outgoing arc from $y$. 
The expected number of pendents with a double arc or with no such alternative is at most
\begin{align}
    n(n-1)\left[p^2 q^{2(n-2)}+2p q^{3(n-2)}\right]=o(1).
\end{align}
For the second term the $2(n-2)$ other arcs at $x$ and the $n-2$ possible alternatives at $y$ are disjoint sets of trials. 
The two terms are respectively
$O(L^2 n^{-0.9})$ and $O(L n^{-0.35})$ in the range $0.9L < 2np \leq K + O(1)$. 
Hence the unretractiveness event agrees with high probability with $\delta(H_1)\ge2$ for $p\leq 1/2$.
Its probability is $F(2np-K)+o(1)$ by Lemma~\ref{lem:degrees}.

\subsection{When the digraph is dense}
Next we consider dense digraphs. 
Suppose $p\ge1/2$. 

If $nq\geq L^4$, then $p^2\ge1/4$ and $n(1-p^2)\geq nq$. 
Apply~\cref{lem:central} to $H_2$.

If $nq\leq L^4$, then let $B=\overline D$ be the loopless digraph of missing arcs. 
Call $\{x,y\}$ a \emph{digon} of $B$ when it contains both arcs.
Let $Z$ count those digons for which at least one endpoint has no other
incident arc of $B$, in either direction. Each unordered pair is counted
once. Such a pair gives a retraction of $D$. If $y$ has no further missing arc, send $x$ to
$y$ and fix all other vertices.

\begin{lemma}\label{lem:digon}
    If $nq\leq L^4$, the events $\{D\text{ is unretractive}\}$ and $\{Z=0\}$
    agree with high probability.
\end{lemma}

\begin{proof}
    With high probability the digons in $B$ are disjoint, there is no arc
    between two different disjoint digons, and the endpoints of a digon have
    no common third neighbor even after forgetting directions. The expected
    numbers of violations are $O(n^3q^4)$, $O(n^4q^5)$ and $O(n^3q^4)$,
    respectively, all $o(1)$.
    For a proper retraction of $D$, take a moved $x$ and its fixed image $y$.
    They form a digon of $B$. Any additional missing arc at $y$ goes to or
    comes from a fixed vertex $v$, since every moved vertex belongs to a digon.
    Arc preservation forces the corresponding arc at $x$ also to be missing.
    This gives a forbidden common neighbor. Hence $Z>0$.
\end{proof}

\begin{lemma}\label{lem:poisson}
    For $nq\to c\in[0,\infty)$, $Z$ converges in distribution to
$\Pois(\mu(c))$. If $nq\to\infty$ and $nq\leq L^4$, then $Z=0$ with high probability.
\end{lemma}

\begin{proof}
    For a given unordered pair, conditional on being a digon of $B$, the
    two endpoints independently have no other incident arc with probability $u=(1-q)^{2(n-2)}$ each. 
    Therefore
    \begin{align}
        \EE Z=\binom n2 q^2(2u-u^2).
    \end{align}
    The subtraction counts a digon with two qualifying endpoints only once.
    
    If $nq\to\infty$, the expectation is at most $(nq)^2 e^{-2q(n-2)}=o(1)$.
    
    Suppose $nq\to c<\infty$.
    Fix $j\ge1$. 
    In $\EE[(Z)_j]$ the ordered $j$-tuples of distinct unordered pairs sharing at least one vertex contribute at most $O_j(n^{2j-1}q^{2j})=o(1)$, because $2j$ specified arcs must all be present in $B$. 
    The $(n)_{2j}/2^j$ tuples with disjoint endpoints have the
    same required-arc probability $q^{2j}$. Conditional on these arcs, an arc
    in $B$ between different pairs has probability $O_j(q)$ by a union bound.
    In its absence the outside trials are independent across all endpoints.
    Thus, writing $u_j=(1-q)^{2(n-2j)}$,
    \begin{align}
        \EE[(Z)_j]=\frac{(n)_{2j}}{2^j}q^{2j}
        \left[(2u_j-u_j^2)^j+O_j(q)\right]+o(1)
        \longrightarrow
        \left[\frac{c^2}{2}(2e^{-2c}-e^{-4c})\right]^j.
    \end{align}
    These are exactly the limiting factorial moments asserted.
\end{proof}

\begin{lemma}
    The minimum of $\exp(-\mu(c))$ with $c \geq 0$ is attained at $t_* \approx 1.067110$ with value $\exp[-\mu(t_*)] \approx0.88092757$.
\end{lemma}

\begin{proof}
    For $t>0$ we have
    \begin{align}
        \mu'(t)=2t e^{-2t}h(t),\qquad h(t)=1-t+(t-\tfrac12)e^{-2t}.
    \end{align}
    For $0<t\leq 1/2$ we have $h(t)\ge1/2$, and for $1/2<t\leq 1$ it is positive.
    For $t\ge1$ we have $h'(t)=-1+2(1-t)e^{-2t}<0$, and $h(t)\to-\infty$.
    Thus $h$ has a unique positive zero $t_* \approx 1.067110$.
    Since $\mu$ vanishes at zero and tends to zero at infinity, the minimum of $\exp[-\mu(t)]$ is $\exp[-\mu(t_*)] \approx 0.88092757$.
\end{proof}

\subsection{Summary for digraphs}

If $p \leq 1/2$, then $\mu(nq)=o(1)$ hence $\exp(-\mu(nq)) \to 1$ is trivial in this regime.  
By considering $H_1$, we have $\Pr(D \text{ is unretractive}) = F(2np - K) + o(1)$. 

For $2np - K \to -\infty$, we have $\Pr(D \text{ is unretractive}) \to 0$. 
Therefore $$\Pr(D \text{ is rigid}) \to 0.$$
For $2np - K \to c$, we have $\Pr(D \text{ is asymmetric}) \to 1$ and $\Pr(D \text{ is unretractive}) \to F(c)$.
Therefore $$\Pr(D \text{ is rigid}) \to F(c).$$
For $2np - K \to +\infty$, we have $\Pr(D \text{ is asymmetric}) \to 1$ and $\Pr(D \text{ is unretractive}) \to 1$.
Therefore $$\Pr(D \text{ is rigid}) \to 1.$$

If $p \geq 1/2$, recall that $H_2$ is unretractive with high probability when $nq \geq L^4$ and the event $\lrbrace{D \text{ is unretractive}}$ and the event $\lrbrace{Z = 0}$ agree with high probability when $nq \leq L^4$. 
By~\cref{lem:digon,lem:poisson} the unretractiveness probability is $\exp[-\mu(nq)]+o(1)$.
Note that $F(2np - K) \to 1$ is trivial in this regime. 

For $2nq - L \to +\infty$, we have $\Pr(D \text{ is asymmetric}) \to 1$ and $\Pr(D \text{ is unretractive}) \to 1$.
Therefore $$\Pr(D \text{ is rigid}) \to 1.$$
For $2nq - L \to c$, we have $\Pr(D \text{ is asymmetric}) \to A(c)$ and $\Pr(D \text{ is unretractive}) \to 1$.
Therefore $$\Pr(D \text{ is rigid}) \to A(c).$$
For $2nq - L \to -\infty$, we have $\Pr(D \text{ is asymmetric}) \to 0$.
Therefore $$\Pr(D \text{ is rigid}) \to 0.$$

\section{Finer error estimate}

In this section we exhibit finer error estimate for unretractiveness probability. 
We do not provide proofs here but they are formalized in Lean 4 as well as the main theorem. 

Let $L=\log n$, $K=L+\log L$, $w\in[a,b]$ and $0\le c\le B$, with fixed
finite bounds. Define
\[
r=\frac{K+w}{n},\qquad p=\frac r2,\qquad u=2p-p^2,\qquad
F(w)=e^{-e^{-w}},\qquad \mu(c)=c^2(e^{-2c}-\tfrac12 e^{-4c}).
\]
For a graph with edge probability $z$, write
\[
m_0(z)=n(1-z)^{n-1},\quad
m_1(z)=n(n-1)z(1-z)^{n-2},\quad M(z)=m_0(z)+m_1(z).
\]
All estimates below are uniform on the indicated intervals.

\begin{theorem}\label{main}
    The four core probabilities satisfy
    \begin{align*}
        \Pr(G(n,r) \text{ is unretractive})     &= e^{-M(r)}+O(L^3/n),\\
        \Pr(D(n,p) \text{ is unretractive})     &= e^{-M(u)}+O((nL)^{-1/2}),\\
        \Pr(G(n,1-r) \text{ is unretractive})   &= e^{-m_1(r)}+O(L^2/n),\\
        \Pr(D(n,1-c/n) \text{ is unretractive}) &= e^{-\mu(c)}+O(1/n).
    \end{align*}
    In the first two rows, replacing $M$ by $m_1$ gives error $O(1/L)$.
    The first three probabilities are $F(w)+O((\log L)/L)$.
\end{theorem}

\begin{theorem}\label{poisson}
    For $Y_i$ the number of vertices of degree $i$ in $G(n,r)$,
    \begin{align}
        d_{\mathrm{TV}}\big(\mathcal{L}(Y_0,Y_1),\Pois(m_0(r))\otimes\Pois(m_1(r))\big)=O(L/n),
    \end{align}
    where $d_{\mathrm{TV}}$ is the total variation distance. 
    The same estimate holds with $r$ replaced by $u$. 
    For $Y_0$ alone the error
    is $O(1/(nL))$.
\end{theorem}

\section*{AI Disclosure}

This paper is a collaboration with Chatgpt 6.3 Astra and Deepseek V4.1 Flash. 
The manuscript is rewritten by \emph{homo sapien} authors for readability. 
Lean formalization is available at Palomar Registry \url{https://palomar-registry.org/entry?id=PALOMAR-2026-12-21-000083&version=1}.

\section*{Acknowledgements}

Da ZHAO (赵达) was supported in part by the National Natural Science Foundation of China (No. 12471324, No. 12501459, No. 12571353), and the Natural Science Foundation of Shanghai, Shanghai Sailing Program (No. 24YF2709000). 
Tianxiao ZHAO (赵天骁) was supported in part by the National Natural Science Foundation of China (No. 12501475).


\end{document}